\documentclass[12pt]{amsart}
\usepackage{amsmath}
\usepackage{amssymb}
\usepackage{amsthm}
\usepackage{amscd}
\usepackage{amsfonts}
\usepackage[english]{babel}
\usepackage[hmargin=1.2in, vmargin=1.2in]{geometry}
\usepackage{hyperref}

\newtheorem{theorem}{Theorem}

\theoremstyle{definition}

\newtheorem{open problem}{Open Problem}

\begin{document}

\title{Kahane's work on Beurling primes}
\author[J. Vindas]{Jasson Vindas}
\address{J.~Vindas \\Department of Mathematics: Analysis, Logic and Discrete Mathematics\\ Ghent University\\
  Krijgslaan 297\\ 9000 Ghent\\ Belgium} 
\email{jasson.vindas@UGent.be}


\begin{abstract} This note surveys Jean-Pierre Kahane's contributions to the theory of Beurling's generalized prime numbers. 
\end{abstract}

\maketitle

\section{Introduction: Beurling generalized numbers}
\label{sa}

Shortly after Hadamard and de la Vall\'{e}e Poussin established the truth of prime number theorem (PNT), Landau gave another proof in 1903 which used relatively weaker information about the counting function of the integers. Landau moved further and applied his ideas to prove that the counting function of prime ideals of the ring of integers of an algebraic number field follows exactly the same asymptotic law as that of the ordinary prime numbers. This suggested that analogs of the PNT could be established for a system of `generalized integers' with a counting function having \emph{significantly less regularity} than that of the positive rational integers. 

In his seminal work \cite{beurling}, Beurling introduced a framework to study how independent the PNT and other results from multiplicative number theory are from the additive structure of the rational integers. Following Beurling\footnote{An alternative, but equivalent, approach is via the concept of arithmetic semigroups, see Knopfmacher's book \cite{knopfmacher} for it.}, a generalized prime number system is simply an unbounded sequence of real numbers 
\[p_{1}\leq p_{2}\leq p_3\leq  \dots\] 
with the only requirement $p_{1}>1$. The (multi-)set of generalized integers is then the multiplicative semigroup generated by the generalized primes and 1. One arranges them in a non-decreasing sequence \[1=n_0<n_{1}\leq n_{2}\leq \dots, \]
where multiplicities are taken into account. (Note that properties such as unique factorization play no role in this context: one even allows repetitions in the primes.) 
The two central objects in this theory are the counting functions of the generalized integers and primes,
\begin{equation*}
N(x)=\sum_{n_{k}\leq x}1\quad \mbox{and} \quad \pi(x)=\sum_{p_{k}\leq x}1\: ,
\end{equation*}
and a chief question consists in showing that if one of counting functions $N(x)$, $\pi(x)$ is ``close'' to its classical counterpart, then so is the other. Implicit in every problem in this area is the challenge of finding \emph{minimal}, if possible \emph{optimal}, assumptions. Beurling was able to show the following abstract version of the PNT:

\begin{theorem}[Beurling's PNT]
\label{th1} If the counting function of a generalized number system satisfies
\begin{equation}
\label{eqK1}
N(x)=ax+O\left(\frac{x}{\log^{\gamma}x}\right)
\end{equation}
with $a>0$ and $\gamma>3/2$, then the PNT in the form 
\begin{equation}
\label{eqK2}
\pi(x)\sim\frac{x}{\log x}
\end{equation}
holds for the generalized primes.
\end{theorem}

Interestingly, Beurling essentially proved that his condition $\gamma>3/2$ is optimal with respect to the scale of asymptotic estimates \eqref{eqK1}. For it, he constructed a `continuous analog' of a number system delivering a counterexample. Based on Beurling's continuous example, Diamond later \cite{diamond2} constructed a discrete generalized number system satisfying \eqref{eqK1} with $\gamma=3/2$ but for which the PNT \eqref{eqK2} fails.

Beurling's Theorem \ref{th1} has been generalized in a variety of ways. This includes PNT with reminders \cite{b26b,d-v2017,hall, malliavin,nyman} or even substantial improvements \cite{kahane1,kahane2,R, s-vindas,zhang2015} further relaxing Beurling's hypothesis \eqref{eqK1}. 
The monograph \cite{diamond-zhangbook} by Diamond and Zhang collects many advances in the theory of Beurling number systems up to 2016. 

\section{Kahane's work}

In this section we shall briefly survey Kahane's contributions to the theory of Beurling generalized primes. 

\subsection{A breakthrough: the Bateman-Diamond $L^2$-conjecture}
In their influential paper \cite{bateman-diamond}, Bateman and Diamond stated a number of conjectures about Beurling primes.
Perhaps the most famous one was their $L^2$-conjecture for the validity of the PNT. 

Note that if the condition \eqref{eqK1} is satisfied, then one must have
\begin{equation}
\label{kahaneeqL2}
\int_{1}^{\infty}\left|\frac{\left(N(x)-ax\right)\log x}{x}\right|^{2}\frac{\mathrm{d}x}{x}<\infty .
\end{equation}
This observation led Bateman and Diamond to conjecture that \eqref{kahaneeqL2} might suffice for showing the PNT \eqref{eqK2}. 

In a conversation in 2011, Kahane told this author that he got interested in the problem already in the decade of the 1980s. His partial progress was documented in his first ever paper \cite{kahane0} about Beurling primes, where he was able to deduce the PNT from the relation
$$
\int_{1}^{\infty}\left|\frac{\left(N(x)-ax\right)\log x}{x}\right|^{\alpha}\frac{\mathrm{d}x}{x}<\infty \qquad\mbox{if } 0<\alpha<2.
$$
Two years later in a \emph{tour de force} in mathematical analysis \cite{kahane1}, Kahane was finally able to affirmatively  answer the Bateman-Diamond $L^2$-conjecture:

\begin{theorem}[Kahane PNT]
\label{thK2} The $L^2$-condition \eqref{kahaneeqL2} ensures the validity of the PNT \eqref{eqK2}.
\end{theorem}

Theorem \ref{thK2} was a breakthrough when achieved by Kahane in 1997. Its proof is rather delicate. Zhang published a simplified version of Kahane's proof in \cite{zhang2015} aiming to make it more accessible for the analytic number theory community. Zhang's article also contains some extensions of Kahane's PNT. We also mention that Kahane himself substantially relaxed the condition \eqref{kahaneeqL2} in \cite{kahane2}, where his generalization makes use of some global weighted Sobolev conditions on the boundary values on $1+i\mathbb{R}$ of the Beurling zeta function\footnote{The Beurling zeta function is defined as $\zeta(s)=\int_{1^{-}}^{\infty} x^{-s}\mathrm{d}N(x)=\sum_{k=0}^{\infty}n^{-s}_{k}$.} $\zeta(s)$ associated with the number system. 
 
 \subsection{His last works}
Kahane published two papers on Beurling numbers in the last decade. The first of such papers dealt with the asymptotic distribution of Beurling generalized integers.

In the reverse direction to Theorem \ref{th1}, Diamond  proved in 1977 \cite{Diamond1977} the following important $L^1$-criterion for generalized integers to have a positive density.

\begin{theorem}[Diamond criterion for asymptotic density]\label{thK3}
Suppose that 
\begin{equation}
\label{gieqK1.1}
\int_{2}^{\infty}\left|\pi(x)-\frac{x}{\log x}\right|\:\frac{\mathrm{d}x}{x^{2}}<\infty.
\end{equation}
Then, there is $a>0$ such that
\begin{equation}
\label{gieqK1.2}
N(x)\sim ax.
\end{equation}
\end{theorem}

Diamond's original proof of Theorem \ref{thK3} was rather involved. It depends upon subtle decompositions of the measure $\mathrm{d}\Pi$ and then an iterative procedure, where $\Pi$ stands for the Riemann weighted generalized prime counting function, that is 
\[\Pi(x)=\pi(x)+ \pi(x^{1/2})/2+ \dots \pi(x^{1/n})/n+\dots\]
In their book \cite[p. 76]{diamond-zhangbook}, Diamond and Zhang asked whether there is a simpler proof of this theorem. 

Two independent solutions to the question posed by Diamond and Zhang appeared: one by Kahane \cite{kahane17} and one by Debruyne and Vindas \cite{d-v2019}. Both methods have in common they employ the Wiener algebra to extract the desired information \eqref{gieqK1.2} from the Beurling zeta function, but they are also different. Kahane's method makes use of a global inversion process, while the Debruyne-Vindas method carries out the inversion via a `local' complex Tauberian theorem. Both methods lead to various interesting extensions of Theorem \ref{thK3}; the interested reader can consult \cite{d-v2019,kahane17} for those generalizations.

We mention that Kahane also  obtained in  \cite{kahane17}  a new sufficient condition for \eqref{gieqK1.2} in terms of the modulus of continuity of the Mellin-Stieltjes transform of the function
\[\pi(x)-\int_{1}^{x}\frac{1-1/u}{\log u} \mathrm{d}u\: ; \]
see \cite[Th\'{e}or\`{e}me 2.1]{kahane17} for details. Furthermore, in the same paper, Kahane discussed a class of Beurling number systems for which \eqref{gieqK1.1} is not only sufficient for \eqref{gieqK1.2}, but also becomes necessary for it. 

There is an important application of Kahane's method from \cite{kahane17} to the study of the Liouville function. In fact, together with Sa\"{i}as, they showed the following theorem in \cite{k-s}. The Liouville function of a number system is defined as 
$\lambda(n_k)=(-1)^{\nu_1+\dots+\nu_m}$ if $n_k= p_{1}^{\nu_1}\dots p_{m}^{\nu_m}$.

\begin{theorem}[Kahane and Sa\"{i}as]\label{thK4} If the generalized primes satisfy \eqref{gieqK1.1}, then 
\begin{equation}\label{eqKlf}
\sum_{k=0}^{\infty}\frac{\lambda(n_k)}{n_k}=0.
\end{equation}
\end{theorem}

Refinements to Theorem \ref{thK4} were obtained in \cite{d-v2019}. Other sufficient conditions for \eqref{eqKlf} may be deduced from the general version of Hal\'{a}sz's theorem discussed in \cite{d-m-v}.

In connection with Theorem \ref{thK3}, let us  point out that conditions on $\pi(x)$ ensuring remainder versions of the asymptotic density law \eqref{gieqK1.2} for the generalized integers have been extensively studied in the literature; see \cite{b, b-d-v20, b-d-v24, diamond1970, h-l, malliavin} for this topic.
 
\subsection{Other works} Kahane also worked in two more topics on Beurling primes: Chebyshev bounds and Littlewood's oscillation theorem.

As we have pointed out, Beurling's Theorem \ref{th1} no longer holds if the exponent $\gamma\leq 3/2$ in \eqref{eqK1}. Diamond showed \cite{diamond1973} that if $\gamma>1$, then the Chebyshev bounds
\begin{equation}
\label{eqK6}  \frac{x}{\log x} \ll \pi(x)\ll \frac{x}{\log x}
\end{equation}
must hold in this case, where here $\ll$ stands for Vinogradov's symbol. He further conjectured \cite{diamond1974} that the weaker condition ($a>1$)
\begin{equation}
\label{eqK7}\int_{1}^{\infty} \frac{|N(x)-ax|}{x^2} \mathrm{d}x<\infty
\end{equation}
might suffice for \eqref{eqK6}. 

In \cite{kahane2}, Kahane refuted this conjecture of Diamond by constructing an ingenious counterexample. It was eventually shown \cite{diamond-zhangbook} that if one augments \eqref{eqK7} with the pointwise bound 
\[
N(x)=a x+O\left(\frac{x }{\log x}\right),
\]
then the Chebyshev bounds \eqref{eqK6} hold true. The most general conditions for Chebyshev bounds available in the literature so far can be found in \cite{t-v}.

Kahane  did also important pioneer work generalizing Littlewood's oscillation theorem for ordinary primes to the context of Beurling primes \cite{kahane3}. Littlewood's oscillation theorem states  \cite{littlewood1914} that
\begin{equation}
\label{eqKli}
\pi(x)=\operatorname*{Li}(x) +\Omega_{\pm}\left(\frac{\sqrt x  \ \log \log \log x }{\log x} \right),
\end{equation}
where $\operatorname*{Li}(x)$  stands for the logarithmic integral and $\Omega$ for the Hardy-Littlewood symbol. In what follows $\zeta(s)=\sum_{k=0}^{\infty}n^{-s}_{k}$  stands for the Beurling zeta function of a generalized number system.
Kahane proved:

\begin{theorem}[Kahane's version of Littlewood's theorem]
\label{th5} Suppose that one of the inequalities 
$$
\pi(x)<\operatorname*{Li}(x)+ O\left(\frac{{x}^{\alpha}}{\log x}\right) \qquad \mbox{or} \qquad \operatorname*{Li}(x)+ O\left(\frac{{x}^{\alpha}}{\log x}\right) <\pi(x)
$$
holds with $1/2\leq \alpha<1$.
\begin{enumerate}
\item [(i)] If $(s-1)\zeta(s)$ has analytic continuation to a complex neighborhood of the real segment $[\beta,1)$ with $\alpha< \beta< 1$, and this analytic continuation has no zeros on $[\beta,1)$, then $(s-1)\zeta(s)$ is analytically continuable to  $\Re e\: s>\beta$ and does not vanish on this open half-plane. 
\item [(ii)] If $(s-1)\zeta(s)$ admits an analytic continuation to a complex neighborhood of  $\Re e\: s\geq \alpha$ and does not vanish on $\Re e\: s>\alpha$, then the number of zeros of $\zeta(s)$ on the segment $\alpha+i[-T,T]$ must be $O(T)$.
\end{enumerate}

\end{theorem}

 Since it is well-known that for ordinary primes the counting function of zeros of the Riemann zeta function on the critical line $1/2+ i\mathbb{R}$ does not have a finite upper density, Kahane's result essentially yields Littlewood's classical result except for the extra factor $\log \log \log x $ in Littlewood's oscillation estimate \eqref{eqKli}. The work of Kahane's preceded many later developments in the area. In particular, the last decade has seen a wealth of advances in the study of zero-density estimates for Beurling zeta functions and oscillation estimates for Beurling primes; see for instance \cite{b26a,b-d23,b-h,R23,R25}.

\end{document}